\documentclass[11pt,leqno]{article}
\usepackage[T1]{fontenc}
\usepackage{lmodern}
\usepackage[margin=1in]{geometry}
\usepackage{amsmath,amssymb,amsthm, mathtools,cite,mathrsfs}
\usepackage{enumerate}
\usepackage{hyperref}
\usepackage{xcolor}

\newtheorem{theorem}{Theorem}[section]
\newtheorem{lemma}[theorem]{Lemma}
\newtheorem{proposition}[theorem]{Proposition}

\theoremstyle{definition}
\newtheorem{definition}[theorem]{Definition}

\theoremstyle{remark}

\numberwithin{equation}{section}

\newcommand{\LA}[1]{\refstepcounter{equation}\text{(\theequation)}\label{#1}}
\newcommand{\LAQ}[2]{\begin{itemize}\item[\LA{#1}]{#2} \end{itemize}}
\newcommand{\LAcustom}[2]{%
  \begingroup
    \renewcommand{\theequation}{#2}%
    \refstepcounter{equation}%
    \text{(\theequation)}%
    \label{#1}%
  \endgroup
}
\newcommand{\LAQcustom}[3]{%
  \begin{itemize}
    \item[\LAcustom{#1}{#2}] #3
  \end{itemize}
}

\newcommand{\eqindent}{\displayindent0pt\displaywidth\textwidth}

\newcommand{\E}{\mathbb E}

\newcommand{\R}{\mathbb R}
\newcommand{\Rn}{\mathbb R^n}
\newcommand{\cF}{\mathcal F}
\newcommand{\cE}{\mathcal E}
\newcommand{\cP}{\mathcal P}
\newcommand{\J}{\mathcal J}

\newcommand{\norm}[1]{\| #1\|}
\newcommand{\abs}[1]{| #1 |}
\newcommand{\set}[1]{\left\{#1\right\}}
\newcommand{\brac}[1]{\left(#1\right)}

\renewcommand{\d}{\partial}
\newcommand{\supp}{\operatorname{supp}}
\newcommand{\void}{\varnothing}

\newcommand{\ntree}{(V,a,t,\mu,\J)}
\renewcommand{\hat}[1]{\widehat{#1}}
\renewcommand{\subset}{\subseteq}
\renewcommand{\phi}{\varphi}

\newcommand{\M}{\mathcal M}

\newcommand{\leaves}{\mathsf{Leaves}}
\newcommand{\child}{\mathsf{Children}}

\newcommand{\ro}{L^{1,p}_{\operatorname{resc}}}
\newcommand{\AS}{\mathcal{AS}}

\usepackage{tikz}
\usetikzlibrary{arrows.meta}
\tikzset{vertex/.style={draw,fill=white,rounded corners=2pt,align=center,font=\small,inner sep=4pt},
edge/.style={line width=.8pt},tag/.style={fill=white,font=\small,inner sep=2pt},
inserted/.style={vertex,dashed},grid/.style={dashed,gray!60}}
\newcommand{\originalcoordinates}{
\coordinate(o)at(0,0);\coordinate(a)at(-1.7,-1.6);\coordinate(b)at(-2.7,-3.5);
\coordinate(c)at(3,-5.3);\coordinate(d)at(0,-5.3);\coordinate(e)at(-3.6,-5.3);\coordinate(f)at(-1.8,-5.3);}

\title{Bounded linear Sobolev extension operators on weighted trees via martingales and complemented subspaces of $\ell_p$}

\author{Fushuai Jiang
\\ Department of Mathematics \\ City University of Hong Kong \\ 
83 Tat Chee Ave, Kowloon, Hong Kong 000000 \\ \texttt{fusjiang@cityu.edu.hk}
\and
Garving~K.~Luli \\ Department of Mathematics \\ University of California - Davis \\ 1 Shields Ave, Davis, CA, USA 95616 \\ \texttt{kluli@math.ucdavis.edu}
}

\begin{document}
\maketitle

\begin{abstract}
    In this paper, we study the problem of extending real-valued functions from the leaves of a finite weighted rooted tree $V = (V,a)$ to all its vertices, with the quality of the extension measured by weighted Sobolev norms. We give an explicit construction of a bounded linear extension operator for $L^{1,p}(V,a)$ ($1 < p < \infty$), whose operator norm is bounded by $2p'(p+p')$. The construction is based on an adapted extension whose slopes form a martingale, and the key estimate involves Hardy's and Doob's inequalities. We also establish an equivalent formulation in terms of uniformly complemented subspaces of $\ell_p^n$. 
\end{abstract}


\section{Introduction}

In this paper, a \emph{weighted rooted tree} (a weighted tree for short) is a pair $(V,a)$, where $V$ is a finite tree with at least one edge and $a=(a_v)_{v\in V\setminus\{o\}}$ is a family of positive real numbers. We use $o$ to denote the root, $\partial V$ the set of leaves, and $\pi(v)$ the parent of $v \neq o$. We identify the set of edges $\set{(\pi(v),v) \mid v \neq o}$ of $V$ with $V\setminus \set{o}$. We use $\d V$ to denote the leaves of $V$. If $v \in V$, we use $\leaves(v) \subset \d V $ to denote the leaves that descend from $v$. We put no other conditions on the tree. In particular, non-leaf vertices can have an arbitrary finite number of children, and leaves can occur at unequal depths.

Let $(V,a)$ be a weighted tree, let $1<p<\infty$, and let $F:V\to\R$. We define the weighted $L^{1,p}$ Sobolev seminorm by
\begin{equation}
 \norm{F}_{L^{1,p}(V,a)}
 :=
 \brac{\sum_{v\ne o}a_v\abs{F(v)-F(\pi(v))}^p}^{1/p},
 \label{eq:sobolev norm on tree}
\end{equation}
where $\pi(v)$ denotes the parent of $v$, $o$ denotes the root of $V$, and $a_v > 0$ for all $v \neq o$. 
Let $\d V$ denote the leaves of $V$. For $f:\partial V\to\R$, we define the weighted $L^{1,p}$ trace seminorm by
\begin{equation}\label{eq:trace-norm}
 \norm{f}_{L^{1,p}(\partial V,a)}
 :=\inf\set{\norm{F}_{L^{1,p}(V,a)} \mid
 F:V\to\R,\ F|_{\partial V}=f}.
\end{equation}
Note that constant functions have zero energy.

\begin{theorem}\label{thm:main-sobolev}
For $1<p<\infty$, let $C_p = 2(p+p')p'$, where $\frac{1}{p} + \frac{1}{p'} = 1$. Then for every finite weighted tree $(V,a)$, there is a linear map $T:\R^{\partial V}\longrightarrow\R^V$
such that 
\begin{equation*}
        \eqindent
        Tf |_{\d V} = f, \quad
        T\mathbf{1}_{\d V} = \mathbf{1}_{V}, \text{\quad and \quad }
         \norm{Tf}_{L^{1,p}(V,a)}
 \le C_p\norm{f}_{L^{1,p}(\partial V,a)}
 \text{ \quad for all $f : \d V \to \R$.}
    \end{equation*}
\end{theorem}

In particular, the operator norm bound $C_p$ is independent of the tree and its weights. The constant \(C_p=2p'(p+p')\) is obtained directly from Hardy's inequality and Doob's maximal inequality. We make no claim of its optimality. 


Theorem~\ref{thm:main-sobolev} is motivated by the Sobolev extension problem on Euclidean spaces. Let $1 < p < \infty$ and let $L^{m,p}(\R^n)$ denote the homogeneous Sobolev space of real-valued functions on $\R^n$ whose distributional derivatives of order $m$ belong to $L^p(\R^n)$. We equip the space with the seminorm
\begin{equation*}
    \norm{F}_{L^{m,p}(\R^n)} = \brac{
    \int_{\R^n} \abs{\nabla^m F(x)}^pdx
    }^{1/p}.
\end{equation*}
If $mp > n$, then the Morrey-Sobolev embedding theorem says that every $F \in L^{m,p}(\R^n)$ admits a continuous representative, so its trace to an arbitrary subset $E\subset \R^n$ can be defined. Given $f:E\to \R$, one can define the trace seminorm
\begin{equation*}
    \norm{f}_{L^{m,p}(E)} := \inf\set{\norm{F}_{L^{m,p}(\Rn)} \mid F \in L^{m,p}(\R^n)\text{ and } F|_E = f}.
\end{equation*}

In~\cite{FIL13-sobolev-op,israel13-L2p}, C.~Fefferman, A.~Israel, and G.K.~Luli showed that for $n < p < \infty$, there is a bounded linear operator $T:L^{m,p}(E) \to L^{m,p}(\Rn)$ such that $Tf|_E = f$ and $\norm{T}_{\operatorname{op}} \leq C(n,m,p)$, where $C(n,m,p)$ is a constant depending only on $n$, $m$, and $p$. They also give an algorithm for fitting Sobolev functions to finite data~\cite{FIL15-sobolevdata-1,FIL15-sobolevdata-2,FIL15-sobolevdata-3}.

The range $n/m < p \leq n$ presents additional difficulties. A particularly important case is the second order planar problem $m = n = 2$. For $p=2$, the extension problem is well-understood because $L^{2,2}\cong \dot H^2$ is a Hilbert space. See also~\cite{mironescu2015traces} for the various complications that arise when $p = 1$.

We give an overview of the results on $L^{2,p}(\R^2)$ extension ($1 < p < 2$). In~\cite{shvartsman14-L2pR2}, P~Shvartsman gave a trace criteria in terms of Menger curvature. In~\cite{drake2025sobolev-simple}, M.~Drake, C.~Fefferman, K.~Ren, and A.~Skorobogatova showed that there exists a bounded linear extension operator for any finite $E\subset \R\times\set{r}$, $r \in \R$, whose operator norm depends only on $p$ as desired. In~\cite{carruth2025example}, J.~Carruth and A.~Israel showed that the extension problem on a certain fractal subset of $\R^2$ can be reduced to a Sobolev extension problem on a radially symmetric binary tree, which is solved by C.~Fefferman and B.~Klartag~\cite{fefferman2023sobolev-tree}. J.~Carruth and A.~Israel also observed a more general reduction phenomenon in~\cite[Theorem~1]{israel2025sobolev-tree}.

In a concurrent preprint~\cite{yang2026sobolev}, D.~Yang, W.~Yuan, and Y.~Zhao announced a solution to the $L^{2,p}(\R^2)$ extension problem, including a characterization of the trace seminorm and the construction of a bounded linear extension operator.

After completing this work, we became aware of their preprint \cite{yang2026sobolev}, whose~\cite[Theorem~2.1]{yang2026sobolev} establishes the same extension result as our Theorem~\ref{thm:main-sobolev} and is used as a key ingredient in their solution.  
Although both approaches use a Dirichlet minimizer to rescale the tree, our construction is substantially different. We construct an explicit extension whose rescaled slopes form a martingale. This structure allows for a direct comparison with arbitrary competing extensions, with the desired norm estimate following from classical Hardy and Doob inequalities. Our result also gives rise to an explicit algorithm, as illustrated in Appendix~\ref{app:example}.

In~\cite{fefferman2023sobolev-tree}, Fefferman and Klartag conjectured that a uniform extension result fails for $p\not=2$ and non-radially symmetric positive edge weights, in connection with the difficulty of uniformly complementing subspaces of $\ell_p$. Both results resolve the conjecture in the affirmative.
Furthermore, our approach also makes the connection with Banach-space geometry explicit, via an equivalent formulation in terms of kernels of laminar integration operators.

We start with some terminology. Let $\Omega$ be a probability space and let $L^0(\Omega)$ be the space of random variables. A finite family $U_1, \cdots, U_n$ of Bernoulli random variables is called \textbf{complete laminar} if the following properties hold. 
    \LAQcustom{eq:CL-1}{CL-1}{For all $1 \leq i,j \leq n$, one of the following identities hold almost surely:
    \begin{equation*}
        U_iU_j  =0  \quad , \quad U_iU_j = U_i \quad,\quad U_i U_j = U_j.
    \end{equation*}}
    \LAQcustom{eq:CL-2}{CL-2}{Let $\mathcal F(U)$ be the finite $\sigma$-algebra (modulo null sets) generated by $U_1, \cdots, U_n$ and let $A \in \mathcal F(U)$ be any atom of positive probability, then there exists $i \in \set{1, \cdots, n}$ such that $U_i = \mathbb I_{A}$ almost surely.}

\begin{theorem}\label{thm:lp complement}
    Let $1 < p < \infty$ and let $C_p = 2p'(p+p')$.
    Let $U_1, \cdots, U_n$ be a complete laminar family of Bernoulli random variables in the sense of~\eqref{eq:CL-1} and~\eqref{eq:CL-2}. 
    Let $\alpha = (\alpha_1, \cdots, \alpha_n)\in \R^n$ such that $\alpha_i \neq 0$ for all $i = 1, \cdots, n$. For $x \in \Rn$, define
    \begin{equation*}
        \mathcal I_\alpha (x) := \left[
        \sum_{i=1}^n \alpha_i x_i U_i
        \right] \in L^0(\Omega) \Big/\sim
    \end{equation*}
    where $X\sim Y$ if $X-Y$ is a constant almost surely. 
    Then there exists a bounded linear map $P_\alpha:\ell_p^n \to \ell_p^n$ with 
    \begin{equation*}
        \text{$P_\alpha^2 = P_\alpha$, $\ker P_\alpha = \ker \mathcal I_\alpha$, and $\norm{P_\alpha}_{\operatorname{op}} \leq C_p$.}
    \end{equation*}
    In other words, $\ker \mathcal I_\alpha$ is $(1+C_p)$-complemented in $\ell_p^n$ via $I - P_\alpha$.
\end{theorem}

Note that if every Bernoulli variable is fair, then the laminar condition implies that $\mathcal I_\alpha$ has at most rank one, and Theorem~\ref{thm:lp complement} holds trivially.

The Sobolev extension problem and the complemented $\ell_p^n$-subspace problem are equivalent.

\begin{theorem}\label{thm:equivalence between Sobolev and lp complement}

Theorem~\ref{thm:main-sobolev} holds if and only if Theorem~\ref{thm:lp complement} holds, with the same constant $C_p$. 
    
\end{theorem}

Our proof will first proceed through the Sobolev extension formulation. It would be interesting to obtain a proof of Theorem~\ref{thm:lp complement} that is qualitatively different from Sobolev extension.

\paragraph{Main idea and the structure of the paper}

We give an overview of the structure of the paper and the main idea in the proof.

Our idea is mainly inspired by~\cite{fefferman2023sobolev-tree}. In~\cite{fefferman2023sobolev-tree}, the tree in consideration is binary with radially-symmetric weights. Using the symmetry, the authors were able to construct an extension using a random walk. The present setting does not assume any symmetry, so we first synchronize the time coordinates to pave the way for a martingale construction. 

As in~\cite[Theorem 2.1]{yang2026sobolev}, our first step is to rescale a tree using its $L^p$ Dirichlet minimizer. 
After rescaling, we augment the tree by introducing artificial vertices, so that along each root-to-leaf path, there is a vertex for every single timestamp. Every function defined on the original tree naturally extends to the augmented tree by linear interpolation along each original edge. On the other hand, the vertices corresponding to each timestamp in the augmented tree give rise to a filtration of $\sigma$-algebras. 

The main difference from the moving-average construction in~\cite{yang2026sobolev} appears in Section~\ref{sect:adapted}. We show that there is an isometric (modulo constants) isomorphism between functions defined on the augmented tree and sequences of random variables adapted to the filtration. As a consequence, seeking an extension from the leaves to the whole tree is the same as seeking a sequence of adapted random variables that match a terminal stage. We define an adapted extension whose slopes form a martingale. The extension is obtained by integrating these slopes over the remaining time intervals. The martingale-difference formula makes both the linearity and the terminal interpolation property transparent.

We prove Theorem~\ref{thm:main-sobolev} in Section~\ref{sect:proof}. We will first control the slope of the extension by a maximal function, which is a classical idea dating back to Calder\'on~\cite{calderon} (also see~\cite{shvartsman2009W1p, shvartsman14-L2pR2} and references therein for related ideas). 
After that, we make use of Doob's maximal inequality and Hardy's inequality to close the estimates. 

Section~\ref{sect:proof-complement} contains the proof of Theorem~\ref{thm:lp complement} and Theorem~\ref{thm:equivalence between Sobolev and lp complement}. 

We also give a worked example for $p = 3/2$ in Appendix~\ref{app:example} to make the construction explicit.

\section{The rescaled tree}
\label{sect:rescaling}

The purpose of rescaling is to equip the tree with a time coordinate
and a probability measure on its leaves, so that the weighted Sobolev
energy can be expressed as an average of one-dimensional Sobolev
energies along root-to-leaf paths.

More precisely, we seek a timestamp function $t:V\to[0,1]$, strictly increasing along every root-to-leaf path, with $t_o=0$ and $t_\lambda=1$ for every $\lambda\in\d V$.
Writing $\ell_v:=t_v-t_{\pi(v)}$, we would like to find a probability measure $\mu$ on $\d V$ and a constant $\J>0$ such that
\[
    a_v=\J\ell_v^{1-p}\mu(\leaves(v)).
\]
Since the measure of $\leaves(v)$ is the sum
of the corresponding measures over the children of $v$, the quantities $a_v\ell_v^{p-1}$ must satisfy a conservation law at each interior vertex. This is precisely the Euler--Lagrange equation for the
$L^p$ Dirichlet minimization problem with boundary values $0$ at the root and $1$ at every leaf.

This observation motivates taking $t:=1-u_*$, where $u_*$
is the $L^p$ Dirichlet minimizer with $u_*(o)=1$ and
$u_*|_{\d V}=0$.
As we shall see, the resulting edge currents determine
the desired probability measure on the leaves.
For $p=2$, this measure is the harmonic measure on $\d V$
viewed from the root $o$, with edge conductances $a_v$.

\begin{definition}\label{def:rescaled tree}
    A \textbf{rescaled weighted tree} is a tuple $\ntree$, where $(V,a)$ is a weighted tree and
    \[
    (t,\mu,\J) \in [0,1]^V\times \mathcal P(\d V) \times (0,\infty)
    \]
    has the following properties.
    \LAQ{eq:rescaling minimizer}{
    There exists a unique function $u_*: V \to \R$ that minimizes
    \begin{equation*}
        \cE_p(u) := \sum_{v \neq o} a_v 
        \abs{u(v) - u(\pi(v))}^p
    \end{equation*}
    among all $u:V \to \R$ with $u(o) = 1$ and $u|_{\d V} = 0$ with energy
    \begin{equation*}
        \begin{split}
        \J := \cE_p(u_*) = \sum_{v \neq o} a_v 
        \abs{u_*(v) - u_*(\pi(v))}^p.
        \end{split}
    \end{equation*}
    }
    \LAQ{eq:rescale-time}{The time stamp $t:= 1-u_*$ satisfies
    \begin{equation*}
        \eqindent
        \text{$t_o = 0$, $t_\lambda = 1$ for all $\lambda \in \d V$, and $\ell_v := t_v - t_{\pi(v)} > 0$ for all $v \neq o$. }
    \end{equation*}
    As a consequence, it takes time $1 = t_\lambda - t_o = \sum\limits_{v\in (o,\lambda]}\ell_v$ to travel from the root to an arbitrary leaf $\lambda \in \d V$.}
    \LAQ{eq:fully support}{$\mu \in \cP(\d V)$ is a fully supported probability measure on $\d V$.}
    \LAQ{eq:weight recovery}{
    $\J$ and $\mu$ satisfy the relation
    \begin{equation*}
        a_v = \J \ell_v^{1-p} \mu(\leaves(v)).
    \end{equation*}
    }
    
\end{definition}

 Note that if we choose $\lambda \in \d V$ according to $\mu$, then for all $v \in V$, $\mu_v = \mu(\leaves(v))$ is the probability that the unique path from $o$ to $\lambda$ passes through $v$, and $\frac{\mu_w}{\mu_v}$ is the probability that the next vertex is $w$ conditioning on the current vertex being $v$.

 See Appendix~\ref{app:rescale} for a concrete computation of a rescaled tree. In particular, see~\eqref{eq:u recursive} and~\eqref{eq:u recursive-2} for a recursive formula for $u_*$.

\subsection{Existence of rescaled trees}

\begin{proposition}\label{prop:rescaling}
    Any weighted tree $(V,a)$ admits a rescaling $\ntree$ in the sense of Definition~\ref{def:rescaled tree}.
\end{proposition}

We note that rescaling does not change the original tree. Instead, it reveals additional information $(t,\mu,\J)$.

\begin{proof}[Proof of Proposition~\ref{prop:rescaling}]

    For convenience, we set
    \begin{equation*}
        \Phi(s) := \abs{s}^p.
    \end{equation*}

    Let $N(s):= \min\set{1,\max\set{0,s}}$, which is $1$-Lipschitz. Since $\Phi$ is increasing on $[0,\infty)$, we have $\Phi(\abs{N(s)-N(t)}) \leq \Phi(\abs{s-t})$, and
    \begin{equation*}
        \cE_p(N\circ u) \leq \cE_p(u)
    \end{equation*}
    for all $u: V \to \R$ with $u(o) = 1$ and $u|_{\d V} = 0$. As a consequence, it suffices to minimize $\cE_p$ over the set
    \begin{equation*}
        \mathcal A := \set{u: V \to \R \mid u(o) = 1, \ u|_{\d V} = 0,\ 0 \leq u \leq 1},
    \end{equation*}
    which is a nonempty compact subset of $[0,1]^V$. Since $\Phi$ is strictly convex and $a_v > 0$ for all $v \neq o$, $\cE_p$ has a unique minimizer
    \begin{equation*}
        u_* \in \mathcal A.
    \end{equation*}

    Next, we want to establish a maximum principle by studying the Euler equation associated with $\cE_p$. 
    Fix an arbitrary $v \in V\setminus (\set{0}\cup \d V)$. Treating $z = u_*(v)$ as a free variable, we differentiate to obtain
    \begin{equation}
        \frac{d}{dz} \cE_p(u_*) = a_v\Phi'(u_*(v) - u_*(\pi(v))) + \sum_{w \in \child(v)} a_w \Phi'(u_*(v)-u_*(w)) = 0.
        \label{eq:euler}
    \end{equation}

    Suppose $v \in V\setminus (\set{0}\cup \d V)$ is a local maximum, i.e., $u_*(v) \geq u_*(v')$ for every neighbor (parent or child) $v'$ of $v$. Then every term in~\eqref{eq:euler} is nonnegative, which forces them to vanish because $\Phi'(s) > 0$ for $s > 0$. Therefore, 
    \[
    u_*(v) = u_*(v') \text{\quad for every neighbor $v'$ of $v$.}
    \]
    The same analysis applies if $v$ is a local minimum. Together with the assumption that $u_*(o) = 1$ and $u_*|_{\d V} = 0$, we can conclude that
    \begin{equation}
        0 < u_*(v) < 1 \text{\quad for all $v \in V\setminus (\set{0}\cup \d V)$.}
        \label{eq:u between 0 1}
    \end{equation}

    Next, we show that $u_*$ is strictly decreasing along every root-to-leaf path, i.e., 
    \begin{equation}
        u_*(\pi(v)) > u_*(v)
        \text{\quad for all $v \neq o$.}
        \label{eq:u decrease}
    \end{equation}
   Let $x \in V\setminus\d V$, and let $V^x$ denote the subtree
consisting of $x$ and all its descendants.
Since $u_*$ is a global minimizer, we also have
\begin{equation*}
    u_*|_{V^x} = \operatorname{argmin}
    \set{ \cE_{p,V^x}(u^x) \mid u^x : V^x \to \R,
    \ u^x(x) = u_*(x), \ u^x|_{\d V^x} = 0 }.
\end{equation*}
Rescaling and applying the proof of~\eqref{eq:u between 0 1}
to the subtree $V^x$, we obtain
\begin{equation*}
    0 \le u_*(y) < u_*(x)
    \text{\quad for all $y \in V^x\setminus\set{x}$.}
\end{equation*}
This proves~\eqref{eq:u decrease}.

    Thanks to~\eqref{eq:u between 0 1} and~\eqref{eq:u decrease}, we may define
    \begin{equation}
        \begin{split}
            t_v &:= 1-u_*(v) > 0\text{ for $v \in V\setminus\set{o}$, and }
            \\
        \ell_v &:= t_v - t_{\pi(v)} = u_*(\pi(v)) - u_*(v) > 0 \text{ for $v \neq o$.}
        \end{split}
    \end{equation}
    It is clear from construction that $t_o = 0$, $t(\lambda) = 1$ for all $\lambda \in \d V$, and
    \begin{equation*}
        \sum_{v \in (o,\lambda]} \ell_v = u_*(o) - u_*(\lambda) = 1
        \text{\quad for all $\lambda \in \d V$.}
    \end{equation*}
    Setting $\J := \cE_p(u_*)$, we have proven properties~\eqref{eq:rescaling minimizer} and~\ref{eq:rescale-time}. 

    We now construct the probability measure. Set
    \[
    \J_v := \frac{1}{p}a_v\Phi'(\ell_v) = a_v\ell_v^{p-1} > 0\text{\quad for each $v \neq o$ so that \quad }
    \J:= \sum_{v \in \child(o)}\J_v.
    \]
    Iteration of the identity~\eqref{eq:euler} 
    implies that 
    \begin{equation*}
        \J_v = \sum_{\lambda \in \leaves(v)}\J_\lambda
        \text{\quad for every $v \neq 0$.}
    \end{equation*}
    Define the probability measure $\mu$ on $\d V$ by
    \begin{equation*}
        \mu(\set{\lambda}) := \frac{\J_\lambda}{\J}
        \text{\quad for each $\lambda \in \d V$.}
    \end{equation*}
    Properties \eqref{eq:fully support} and \eqref{eq:weight recovery} follow by construction. 

    This concludes the proof.
    
\end{proof}

\subsection{Sobolev seminorm on rescaled trees}

For the rest of this section, we fix a rescaled tree $\ntree$ in the sense of Definition~\ref{def:rescaled tree}.

Let $F : V \to \R$. We define the rescaled Sobolev energy on the rescaled tree by
\begin{equation}
    \begin{split}
        \cE_{p,\operatorname{resc}} (F) 
        &= \J \cdot \sum_{v \neq o} \mu_v \ell_v^{1-p} \abs{F(v) - F(\pi(v))}^p
    \\
    &=
    \J \cdot \E_{\lambda \sim \mu} \sum_{v \in (o,\lambda]} \ell_v^{1-p} \abs{F(v) - F(\pi(v))}^p
    \end{split}
    \label{eq:modular-std}
\end{equation}
and
\begin{equation}
    \norm{F}_{\ro(V)} := \cE_{p,\operatorname{resc}} (F)^{1/p}.
    \label{eq:orlicz norm}
\end{equation}
Here, $\mu_v := \mu(\leaves(v))$,
$\lambda \sim \mu$ means a random leaf $\lambda$ is sampled according to $\mu$, and $(o,\lambda]$ is the unique path from the root to $\lambda$.
We also define the associated trace seminorm for $f: \d V \to \R$ by
\begin{equation*}
    \norm{f}_{\ro(\d V)} := \inf\set{\norm{F}_{\ro(V)} \mid F:V \to \R \text{ and } F|_{\d V } = f}
\end{equation*}
The rescaling identity~\eqref{eq:weight recovery} implies
\begin{equation}
    \cE_{p,\operatorname{resc}} (F)^{1/p} = \norm{F}_{L^{1,p}(V,a)}.
    \label{eq:rescaled equivalence}
\end{equation}

The main technical theorem of the paper is the following.

\begin{theorem}\label{thm:main-Sobolev-rescaled}
    Let $V = \ntree$ be a rescaled tree in the sense of Definition~\ref{def:rescaled tree}. There exists a linear operator $T:\R^{\d V} \to \R^V$ such that
    \begin{equation}
        \eqindent
        Tf |_{\d V} = f, \quad
        T\mathbf{1}_{\d V} \equiv \mathbf{1}_{V}, \text{\quad and \quad }
         \norm{Tf}_{\ro(V)}
 \le C_p\norm{f}_{\ro(\partial V)}
 \text{ \quad for all $f : \d V \to \R$.}
    \end{equation}
    We can take the constant $C_p = 2p'(p + p')$, with $p'$ being the H\"older conjugate of $p$.  
\end{theorem}

\section{Adapted extensions}
\label{sect:adapted}

In this section, we reformulate the extension problem in Theorem \ref{thm:main-Sobolev-rescaled} in terms of constructing a sequence of random variables, whose rescaled slopes form a martingale.

\subsection{Augmenting a rescaled tree}
\label{sect:tree augmentation}

 Let
\begin{equation*}
    0 = s_0 < s_1 < \cdots < s_M = 1
\end{equation*}
denote the distinct elements from $\set{t_v : v\in V}$. We also define the increments
\begin{equation}
    \delta_k := s_k - s_{k-1} \text{\quad for $1 \leq k \leq M$.}
    \label{eq:deltak}
\end{equation}

We now augment the tree $V$ and the timestamp function $t$ as follows.
\LAQ{eq:timestamp augmented}{For each original edge $(\pi(v),v)$
and each $k$ with $t_{\pi(v)} < s_k < t_v$, we introduce a new
artificial vertex $z_{v,k}$ with augmented timestamp
    \begin{equation*}
        \eqindent
        \hat{t}_{z_{v,k}} := s_k.
    \end{equation*}
    For the original vertices, we set $\hat t_v := t_v$.}
\LAQ{eq:vertex augmented}{The augmented set of vertices is
    \begin{equation*}
        \eqindent
        \hat V:= V \sqcup \set{z_{v,k} \mid v \neq o,\ 
        t_{\pi(v)} < s_k < t_v}.
    \end{equation*}
    Here, $\sqcup$ denotes the disjoint union, as all the
    artificial vertices are new and distinct. We subdivide each
    original edge at its artificial vertices in increasing
    timestamp order, and use $\hat\pi$ to denote the resulting
    parent map.}

Note that the augmented tree $\hat V$ has the same root and leaves as $V$.

For $0 \leq k \leq M$, we define the $k$-th level of $\hat V$ by
\begin{equation*}
    \hat V_k := \set{w \in \hat V : \hat t_{w} = s_k}.
\end{equation*}
Every root-to-leaf path in the augmented tree $\hat V$ contains exactly one vertex at every level. 

See Appendix~\ref{app:augment} for an illustration. 

\subsection{Finite filtration and adapted sequence}

Let $\mu$ be the probability measure on $\d V = \d \hat V$ from the rescaling. 
For each $k \in \set{0,1,\cdots, M}$, the sets
\begin{equation*}
    \cP_k := \set{\leaves(w) : w\in \hat V_k}
\end{equation*}
form a partition of $\d V$ into nonempty sets of positive $\mu$-mass. Define
\begin{equation*}
    \cF_k := \set{\bigcup_{S \in B} \mid B \subset \cP_k}.
\end{equation*}
It is straightforward to verify that $\cF_k$ is a $\sigma$-algebra on $\d V$ with atoms (i.e., minimal nonempty members) being blocks of $\cP_k$. 

Since each $\cP_k$ refines $\cP_{k-1}$, we have a finite filtration
\begin{equation}
   \set{\void,\d V} = \cF_0 \subset \cF_1 \subset \cdots \subset \cF_M = 2^{\d V}.
   \label{eq:filtration}
\end{equation}
Consecutive $\sigma$-algebras may coincide. 

\medskip

We introduce the key definition of this section.

\begin{definition}\label{def:adapted extension}
    A sequence $X = (X_k)_{k=0}^M$ of real-valued functions on $\d V$ is \textbf{adapted} to the filtration~\eqref{eq:filtration} if $X_k$ is constant on every block of $\cP_k$ (so that $X_k$ is $\cF_k$-measurable). We use
    \begin{equation*}
\AS(p,\delta):= \set{X = (X_k)_{k=0}^M \mid \text{$X$ is adapted}}
    \end{equation*}
    to denote the vector space of adapted sequences with $\delta$ as in~\eqref{eq:deltak}. 
    We call $X \in \AS(p,\delta)$ an \textbf{adapted extension} of $f:\d V\to \R$ if $X_M = f$. 
\end{definition}

By definition, for every $(X_k)_{k=0}^M \in \AS(p,\delta)$, $X_0$ is constant on $\d V$.

\medskip

We claim that there is a linear isomorphism
\begin{equation}
    \set{G: \hat V \to \R} \cong \AS(p,\delta).
    \label{eq:iso adapted sequence and vertex functions}
\end{equation}

If $G: \hat V \to \R$, then $G$ gives rise to an adapted sequence
\begin{equation}
    G_k(\lambda) := G(w_k(\lambda)).
    \label{eq:iso vertex to adapted}
\end{equation}
Here, $w_k(\lambda) \in \hat V_k$ denotes the $k$-th level vertex on the path $[o,\lambda]$. 

Conversely, any adapted sequence $(X_k)_{k=0}^M$ determines a function $X:\hat V \to \R$ by
\begin{equation}
    X(w) := X_k(\lambda) \text{\quad for $w \in \hat V_k$ and $\lambda \in \leaves(w)$.}
    \label{eq:iso adapted to vertex}
\end{equation}

These constructions are clearly linear, so~\eqref{eq:iso adapted sequence and vertex functions} holds.

\medskip

Recall the rescaled energy $\cE_{p,\operatorname{resc}}$ from ~\eqref{eq:modular-std} and the step size $\delta_k = s_{k}-s_{k-1}$ from~\eqref{eq:deltak}. We use the shorthand notation
\begin{equation*}
    \mu_w := \mu(\leaves(w)).
\end{equation*}

\begin{itemize}
    \item Let $G:\hat V \to \R$. We define
    \begin{equation}
        \eqindent
        \hat\cE_{p,\operatorname{resc}}(G) := \J \cdot \sum_{k=1}^M \delta_k^{1-p}
        \sum_{w\in \hat V_k}\mu_w \abs{G(\hat\pi(w))-G(w)}^p.
        \label{eq:modular-refined}
    \end{equation}
    \item Let $X = (X_k)_{k=0}^M$ be an adapted sequence. Define
    \begin{equation}
        \eqindent
        \begin{split}
            \hat\cE_{p,\delta}(X) &:= \J \cdot \sum_{k=1}^M \delta_k  ^{1-p}\E\abs{X_k - X_{k-1}}^p 
        \text{, and }
        \\
        \norm{X}_{\AS(p,\delta)} &:=
         \hat\cE_{p,\delta}(X)^{1/p} .
        \end{split}
        \label{eq:modular-adapted}
    \end{equation}
\end{itemize}

We will show in the next section that the isomorphism in~\eqref{eq:iso adapted sequence and vertex functions} is also an isometry.

\subsection{Isometry between adapted sequences and functions on augmented trees}

Let $F : V \to \R$. We use $\hat F: \hat V \to \R$ to denote the edge-wise affine extension of $F$, i.e., 
\begin{equation}
    \hat F(w) = \begin{cases}
        F(w) &\text{ if $w \in V$}
        \\[1em]
        \displaystyle\frac{t_v - s_k}{\ell_v}F(\pi(v)) + \frac{s_k - t_{\pi(v)}}{\ell_v} F(v)
        &\text{ if $w = z_{v,k}$ (recall~\eqref{eq:vertex augmented})}
    \end{cases} \ .
    \label{eq:affine}
\end{equation}

Recall $\cE_{p,\operatorname{resc}}$ from~\eqref{eq:modular-std}, $\hat\cE_{p,\operatorname{resc}}$ from~\eqref{eq:modular-refined}, and $\hat\cE_{p,\delta}$ from~\eqref{eq:modular-adapted}. The main lemma of this section is the following.

\begin{lemma}\label{lem:equivalence}
    For every $F:V \to \R$ and $G : \hat V \to \R$, we have the following.
    \begin{align}
        \hat\cE_{p,\operatorname{resc}}(\hat F ) &= \cE_{p,\operatorname{resc}}(F), \label{eq:equiv-1}
        \\
        \cE_{p,\operatorname{resc}}( G|_{V}) &\leq \hat\cE_{p,\operatorname{resc}}(G), \text{ and } \label{eq:equiv-2}
        \\
        \hat \cE_{p,\operatorname{resc}}(G) &= \hat\cE_{p,\delta}(G). \label{eq:equiv-3}
    \end{align}
    In~\eqref{eq:equiv-3}, we identify $G$ with its adapted sequence via~\eqref{eq:iso adapted sequence and vertex functions}.
    As a consequence, for every function $f:\d V \to \R$,
    \begin{equation}
       \norm{f}_{\ro(\d V) }
       = \inf_{F|_{\d V = f}} \norm{F}_{\ro(V)} = \inf_{G|_{\d V} = f}\norm{G}_{\ro(\hat V)} 
       = \inf_{X\in \AS(p,\delta), \ X_M = f}\norm{X}_{\AS(p,\delta)}.
       \label{eq:equivalence of norms}
    \end{equation}
\end{lemma}

\begin{proof}
    Let $v \in V\setminus \set{o}$ and let $(\pi(v),v)$ be an original edge.
Set
\[
    K(v):=\set{k \mid t_{\pi(v)}<s_k\leq t_v}.
\]
Let $w_k$ denote the vertex at level $k$ along the path
$[\pi(v),v]$ in $\hat V$.
We have
\begin{equation}
    \sum_{k \in K(v)}\delta_k = \ell_v
    \text{\quad and \quad}
    \mu_{w_k} = \mu_v \text{ for all $k \in K(v)$.}
    \label{eq:path length}
\end{equation}

    We begin with~\eqref{eq:equiv-1}.
    
    Let $F:V \to \R$. Since the extension $\hat F$ defined by~\eqref{eq:affine} is edge-wise affine, the slope is edge-wise constant:
    \begin{equation}
        \frac{\hat F(w_k) - \hat F(w_{k-1})}{\delta_k} = \frac{F(v) - F(\pi(v))}{\ell_v}.
        \label{eq:constant slope}
    \end{equation}
    The total contribution of all refined segments contained in the original edge $(\pi(v),v)$ is then
    \begin{equation}
       \begin{split}
           \J\cdot \sum_{k\in K(v)} \delta_k^{1-p}\mu_v \abs{\hat F(w_k) - \hat F(w_{k-1})}^p 
           &=_{\text{\eqref{eq:constant slope}}} \J \mu_v \ell_v^{-p} \sum_{k \in K(v)}\delta_k \abs{F(v)-F(\pi(v))}^p
           \\
           &= \J \mu_v \ell_v^{-p}\brac{\sum_{k\in K(v)}\delta_k}\abs{F(v)-F(\pi(v))}^p
           \\
           &=_{\text{\eqref{eq:path length}}} \J \mu_v \ell_v^{1-p} \abs{F(v)-F(\pi(v))}^p.
       \end{split}
    \end{equation}
    Summing over all original edges, we see that~\eqref{eq:equiv-1} holds.

    Now we prove~\eqref{eq:equiv-2}.

    Let $G:\hat V \to \R$. For $k\in K(v)$, we set
    \begin{equation*}
        \gamma_k := G(w_k) - G(w_{k-1}),
    \end{equation*}
    so that we have a telescoping identity
    \begin{equation}
        \frac{G(v) - G(\pi(v))}{\ell_v} = \sum_{k\in K(v)} \frac{\delta_k}{\ell_v} \frac{\gamma_k}{\delta_k}
        \label{eq:telescope}
    \end{equation}
    Since $\sum_k \delta_k/\ell_v = 1$, we may apply Jensen's inequality to~\eqref{eq:telescope} to obtain
    \begin{equation*}
        \ell_v^{-p}\abs{G(v) - G(\pi(v))}^p
        \leq \sum_{k\in K(v)} \ell_v^{-1}\delta_k^{1-p}\abs{\gamma_k}^p.
    \end{equation*}
    Multiplying by $\J\mu_v\ell_v$, we have
\begin{equation}
    \J \mu_v \ell_v^{1-p}\abs{G(v) - G(\pi(v))}^p
    \leq 
    \J\mu_v \sum_{k\in K(v)} \delta_k^{1-p}
    \abs{G(w_k) - G(w_{k-1})}^p.
    \label{eq:restriction-energy}
\end{equation}
    Summing over all original edges $(\pi(v),v)$, we see that~\eqref{eq:equiv-2} holds.

    Finally, we prove~\eqref{eq:equiv-3}.

    We identify $G:\hat V \to \R$ with its adapted sequence $G = (G_k)_{k=0}^M$ given by~\eqref{eq:iso vertex to adapted}. 

    If $\lambda \in \leaves(w)$ and $w \in \hat V_k$, we have
    \[
    G_k(\lambda) - G_{k-1}(\lambda) = G(w) - G(\hat\pi(w))
    \]
    It follows that
    \begin{equation*}
        \begin{split}
           \delta_k^{-p} \E \abs{G_k - G_{k-1}}^p
            &= 
            \delta_k^{-p}\sum_{\lambda \in \d V} \mu(\set{\lambda}) \abs{G_k(\lambda) - G_{k-1}(\lambda)}^p
            \\
            &= \delta_k^{-p}\sum_{w \in \hat V_k}\sum_{\lambda \in \leaves(w)} \mu(\set{\lambda}) \abs{G(w) - G(\hat\pi(w))}^p
            \\
            &= \delta_k^{-p}\sum_{w \in \hat V_k}\mu_w \abs{G(w) - G(\hat\pi(w))}^p.
        \end{split}
    \end{equation*}
    The identity~\eqref{eq:equiv-3} follows once we multiply both sides by $\J\delta_k$ and sum over $k$.

    Finally, we explain the equivalence of seminorms~\eqref{eq:equivalence of norms}.

    \begin{itemize}
        \item The first identity is the definition of the trace norm.  

        \item For the second identity,~\eqref{eq:equiv-1} implies that $\norm{\hat F}_{\ro(\hat V)} = \norm{F}_{\ro(V)}$ for all $F:V \to \R$ and its edge-wise affine extension $\hat F:\hat V \to \R$. This shows $\norm{F}_{\ro(V)} \geq \inf\limits_{G|_{\d V} = f}\norm{G}_{\ro(\hat V)} $. The reverse inequality follows from~\eqref{eq:equiv-2}.

        \item The third identity follows from~\eqref{eq:equiv-3}. 
    \end{itemize}

    This concludes the proof of the lemma. 
    
\end{proof}

\subsection{Adapted extension formula}

Recall the filtration~\eqref{eq:filtration}. Let $g:\d V \to \R$. We define
\begin{equation}
    E_j g:= \E[g \mid \cF_j]
    \text{\quad and \quad}
    D_jg := E_jg - E_{j-1}g. 
    \label{eq:Ek and Dj}
\end{equation}
Explicitly, if $A_k(\lambda) \in \cF_k$ containing $\lambda$ is minimal, then
\[
E_kg(\lambda) = \frac{1}{\mu(A_k(\lambda))}\sum_{\lambda' \in A_k(\lambda)} \mu(\set{\lambda'})g(\lambda').
\]

Recall the increments~\eqref{eq:deltak}.
For convenience, we also set
\begin{equation}
    \Delta_j := \sum_{k=j}^M \delta_k = 1 - s_{j-1}
    \text{\quad for $j = 1, \cdots, M+1$.}
    \label{eq:Delta-j}
\end{equation}

The heart of the matter is the following.

\begin{theorem}\label{thm:main-adapted}
    Let $\ntree$ be a rescaled tree in the sense of Definition~\ref{def:rescaled tree}. Let $\hat V$ be the augmentation of $V$ via~\eqref{eq:timestamp augmented} and~\eqref{eq:vertex augmented}. The map 
    \begin{equation}
         \begin{split}
        T_{\delta} : \R^{\d V} \to \AS(p,\delta)
        \quad,\quad
        f \mapsto X_k^f &:= E_0 f + \sum_{j=1}^k \frac{\sum_{i=j}^k\delta_i}{\Delta_j} D_jf 
        \\
        &= \E[f] + \sum_{j=1}^k \frac{s_k - s_{j-1}}{1 - s_{j-1}}
        \Big(
        \E[f \mid \cF_j] - \E[f \mid \cF_{j-1}]
        \Big)
    \end{split} 
    \label{eq:adapted extension}
    \end{equation}
    is linear, preserves constants, and provides an adapted extension of $f:\d V \to \R$ in the sense of Definition~\ref{def:adapted extension}. Moreover, there exists a constant $C_p = 2p'(p+p')$ such that
    \begin{equation}
        \norm{T_{\delta} f}_{\AS(p,\delta)} \leq C_p \norm{f}_{\ro(\d V)}
    \end{equation}
    with $\norm{\cdot}_{L^{1,p}_{\operatorname{resc}}(\d V)}$ defined in~\eqref{eq:orlicz norm} and $\norm{\cdot}_{\AS(p,\delta)}$ defined in~\eqref{eq:modular-adapted}. 
\end{theorem}

See Appendix~\ref{app:extension} for a concrete computation. 

\medskip

We make a simple but crucial observation. 

\begin{proposition}\label{prop:martingale}
    Let $f:\d V \to \R$ and let $X^f := T_\delta f$ with $T_\delta$ as in Theorem~\ref{thm:main-adapted}. Set
    \begin{equation*}
        S_0 \equiv 0 
        \text{\quad and \quad}
        S_k = \frac{X_k^f - X_{k-1}^f}{\delta_k} = \sum_{j=1}^k \frac{D_j f}{\Delta_j}
        \text{ for $1 \leq k \leq M$.}
    \end{equation*}
    Then $(S_k)_{k=0}^M$ is a martingale with respect to the filtration $(\cF_k)_{k=0}^M$ in~\eqref{eq:filtration}.
\end{proposition}

\begin{proof}
Fix \(1\leq k\leq M\). A direct computation from~\eqref{eq:adapted extension} shows that
\begin{equation*}
    S_k = \frac{X_k^f - X_{k-1}^f}{\delta_k} = \sum_{j=1}^k \frac{D_j f}{\Delta_j}
    \text{\quad and \quad}
    S_k-S_{k-1}
=
\frac{D_kf}{\Delta_k}.
\end{equation*}
By the tower property (see, e.g.,~\cite[Prop. 2.6.33]{Martingale-Book}),
\begin{equation*}
    E_{k-1}(D_kf)
=
E_{k-1}E_kf-E_{k-1}f
=
E_{k-1}f-E_{k-1}f
=
0.
\end{equation*}
Consequently,
\begin{equation*}
    E_{k-1}S_k
=
S_{k-1}
+
\frac{E_{k-1}(D_kf)}{\Delta_k}
=
S_{k-1}.
\end{equation*}
This proves the proposition.
\end{proof}

\section{Proof of Theorem~\ref{thm:main-adapted} and its consequences}
\label{sect:proof}

Recall from Proposition~\ref{prop:martingale} that the slopes of an adapted extension form a martingale. The main idea here is to pass the Sobolev estimate to an estimate of a certain maximal function.

\subsection{Two classical inequalities}

Recall the following quantities from~\eqref{eq:deltak} and~\eqref{eq:Delta-j}:
\begin{itemize}
    \item A sequence $\delta = (\delta_i)_{i=1}^M \in \R^M$ such that $\delta_i > 0$ and $\sum_i \delta_i = 1$;
    \item A companion tail sequence $\Delta_j := \sum_{i=j}^M \delta_i$ for $1 \leq j \leq M$ and $\Delta_{M+1} = 0$.
\end{itemize}

We define a matrix $K_\delta : \R^M \to \R^M$ with action given by
\begin{equation}
    (K_\delta x)_k = \sum_{i=1}^M \frac{\delta_i x_i}{\max\set{\Delta_i,\Delta_k}}.
    \label{eq:Kdelta}
\end{equation}

We equip $\R^M$ with the weighted $\ell_p$ norm
\begin{equation*}
    \norm{x}_{\ell_p^M(\delta)} := 
    \brac{
    \sum_{i=1}^M
    \delta_i \abs{x_i}^p
    }^{1/p}.
\end{equation*}

The following Hardy Inequality is a variant of a classical result~\cite{hardylittewood-inequalities} and is likely known. We supply the proof here since we do not know of a direct reference.

\begin{lemma}[Hardy's Inequality]
\label{lem:Hardy}
There exists a constant $C_{p} < \infty$ such that
\begin{equation}
    \norm{K_\delta x}_{\ell_p^M(\delta)} \leq 
    C_{p}
    \norm{x}_{\ell_p^M(\delta)}.
    \label{eq:hardy}
\end{equation}
We may take $C_{p} = p + p'$.
\end{lemma}

\begin{proof}
    Since $K_\delta$ has positive entries, it suffices to consider the scenario $x_i \geq 0$ for all $i = 1, \cdots, M$. Set
    \begin{equation*}
        Q_i := (\Delta_{i+1}, \Delta_i] \text{\quad for $1 \leq i \leq M$.}
    \end{equation*}
    Each $Q_i$ has measure $\delta_i$ and they partition $(0,1]$. Define the nonnegative step function
    \begin{equation}
        h(t) := \sum_{i=1}^M x_i \mathbb{I}_{Q_i}(t)
        \text{\quad so that \quad}
        \norm{h}_{L^p([0,1])} = \norm{x}_{\ell^p_\delta}.
        \label{eq:h=x}
    \end{equation}

    For any $i,k \in \set{1,\cdots, M}$, if $s \in Q_i$ and $t \in Q_k$, we have $s \leq \Delta_i$ and $t \leq \Delta_k$, so 
    \begin{equation*}
        \frac{1}{\max\set{\Delta_i,\Delta_k}} \leq \frac{1}{\max\set{s,t}}.
    \end{equation*}
    It follows that for any $t \in Q_k$,
    \begin{equation}
        (K_\delta x)_k = \sum_{i=1}^M  \frac{\int_{Q_i}h(s)ds}{\max\set{\Delta_i,\Delta_k}} \leq \int_{0}^1 \frac{h(s)ds}{\max\set{s,t}} =
        \underbrace{
        \frac{1}{t}\int_{0}^t h(s)ds
        }_{=: Ah(t)}
        +
        \underbrace{
        \int_t^1 \frac{h(s)}{s}ds
        }_{=: Bh(t)}.
        \label{eq:A+B}
    \end{equation}

    We first estimate the term $Ah(t)$. We use a change of variable $s = ut$ to write
    \begin{equation}
        Ah(t) = \int_{0}^1 \mathcal (\mathcal D_uh)(t)du,
        \label{eq:Bochner}
    \end{equation}
    where $\mathcal D_u h(t):=h(ut)$. Viewing \eqref{eq:Bochner}
as a Bochner integral in $L^p([0,1])$, we apply the triangle
inequality to obtain
    \begin{equation}
       \norm{Ah}_{L^p([0,1])} 
            \leq \int_{0}^1 \norm{\mathcal D_u h}_{L^p([0,1])} du
         \leq \norm{h}_{L^p}\int_{0}^1 u^{-1/p} du = p'\norm{h}_{L^p([0,1])}.
         \label{eq:A estimate}
    \end{equation}

    Similarly, for the operator $B$, we use the change of variable $s = ut$ and extend $h$ by zero outside $[0,1]$, so that $Bh(t) = \int_{1}^\infty \mathcal D_u h(t) \frac{du}{u}$. By the triangle inequality again,
    \begin{equation}
        \norm{Bh}_{L^p([0,1])} \leq \int_{1}^\infty \norm{\mathcal D_u h}_{L^p}\frac{du}{u} \leq \norm{h}_{L^p}\int_{1}^\infty u^{-1/p} \frac{du}{u} = p\norm{h}_{L^p}.
        \label{eq:B estimate}
    \end{equation}
    The lemma follows from~\eqref{eq:h=x}--\eqref{eq:B estimate}.
    
\end{proof}


\begin{lemma}[Doob's maximal inequality]
    \label{lem:doob}
    Let $\Omega$ be a finite measure space and
    let $\xi = (\xi_j)_{j=0}^m$ be a martingale in $L^p(\Omega)$, $1 < p \leq \infty$. Let $\M\xi := \max\limits_{0\leq j \leq m}\abs{\xi_j}$. Then
    \begin{equation*}
        \norm{\M \xi}_{L^p(\Omega)} \leq p'\norm{\xi_m}_{L^p(\Omega)}.
    \end{equation*}
\end{lemma}



See \cite[Theorem 3.2.2]{Martingale-Book}

\subsection{Proof of main extension theorems}
\label{sect:proof-extension}

We first control the slope of the extension by maximal functions. 

\begin{lemma}\label{lem:competing slope}
    Let $X = (X_i)_{i=0}^M \in \AS(p,\delta)$ be an arbitrary
adapted extension of $f:\d V \to \R$ (so $X_M = f$).
For each $i = 1, \cdots, M$, let
\begin{equation*}
    z_i := \frac{X_i - X_{i-1}}{\delta_i}
    \text{\quad , \quad}
    \xi_j^{(i)} := E_j \abs{z_i} = \E[\abs{z_i}\mid \cF_j]
    \text{\quad , and \quad}
    \Xi^{(i)} := \max_{0\leq j \leq M}\xi_j^{(i)},
\end{equation*}
where $(\cF_j)_{j=0}^M$ is the filtration in~\eqref{eq:filtration}.
Set $\Xi := (\Xi^{(i)})_{i=1}^M$.
Let $Y:= T_\delta f$ with $T_\delta$ as in~\eqref{eq:adapted extension}.
Then, for $1\leq k\leq M$,
\begin{equation}
    \frac{\abs{Y_k - Y_{k-1}}}{\delta_k}
    \leq 2\sum_{i=1}^M
    \frac{\delta_i \Xi^{(i)}}{\max\set{\Delta_i,\Delta_k}}
    = 2(K_\delta \Xi)_k,
\end{equation}
with $K_\delta$ as in~\eqref{eq:Kdelta}.
\end{lemma}

\begin{proof}
    Recall the operators $E_j $ and $ D_j$ from~\eqref{eq:Ek and Dj}. Whenever $j > i$, we have
    \begin{equation*}
        E_jz_i = z_i = E_{j-1}z_i,
    \end{equation*}
    so $D_jz_i = 0$.
    Applying $D_j$ to the telescoping identity $f = X_M = X_0 + \sum_{i=1}^M \delta_i z_i$ gives
    \begin{equation}
        D_j f = D_jX_0 + \sum_{i=1}^M \delta_i D_j z_i = \sum_{i = j}^M \delta_i D_j z_i.
        \label{eq:Djf}
    \end{equation}
    On the other hand,
    \begin{equation*}
        Y_k - Y_{k-1} = \frac{\delta_k}{\Delta_k} D_k f + \sum_{j=1}^{k-1}\frac{D_j f}{\Delta_j}\brac{\sum_{i=j}^{k}\delta_i - \sum_{i=j}^{k-1}\delta_i} = \delta_k \sum_{j=1}^k \frac{D_j f}{\Delta_j},
    \end{equation*}
    so \eqref{eq:Djf} implies
    \begin{equation}
        \frac{Y_k - Y_{k-1}}{\delta_k} =  \sum_{j=1}^k \frac{D_j f}{\Delta_j} = \sum_{j=1}^k \frac{1}{\Delta_j}\sum_{i=j}^M \delta_i D_j z_i = \sum_{i=1}^M \delta_i \sum_{j=1}^{\min\set{k,i}}\frac{D_j z_i}{\Delta_j}.
        \label{eq:Yk-Yk-1}
    \end{equation}

    We begin with the inner sum in~\eqref{eq:Yk-Yk-1}. Fix $i$ and let $m = \min\set{k,i}$. We have two telescoping identities
    \begin{equation}
        \begin{split}
            \sum_{j=1}^{m} \frac{D_jz_i}{\Delta_j} 
            &= 
            \frac{E_{m}z_i}{\Delta_m} - \frac{E_0z_i}{\Delta_1} - \sum_{j=1}^{m-1}\brac{\frac{1}{\Delta_{j+1}} - \frac{1}{\Delta_j}}E_jz_i \ ;
            \\
            \frac{1}{\Delta_m} 
            &= \frac{1}{\Delta_1} +\sum_{j=1}^{m-1}\brac{\frac{1}{\Delta_{j+1}}- \frac{1}{\Delta_j}}.
        \end{split}
        \label{eq:telescope-2}
    \end{equation}
    Taking the absolute value of the inner sum in~\eqref{eq:Yk-Yk-1} and using~\eqref{eq:telescope-2}, we have
    \begin{equation}
        \begin{split}
            \abs{\sum_{j=1}^m \frac{D_jz_i}{\Delta_j}}
            &\leq \frac{1}{\Delta_m}\abs{E_mz_i} + \frac{1}{\Delta_1}\abs{E_0 z_i}
             + \sum_{j=1}^{m-1}\brac{\frac{1}{\Delta_{j+1}}-\frac{1}{\Delta_j}}\abs{E_jz_i}
             \\
             &\leq \brac{\frac{1}{\Delta_m} + \frac{1}{\Delta_1} + \sum_{j=1}^{m-1}
             \brac{\frac{1}{\Delta_{j+1}}-\frac{1}{\Delta_j}}
             } \Xi_i
             \\
             &\leq \frac{2 \Xi_i}{\max\set{\Delta_i,\Delta_k}}.
        \end{split} 
        \label{eq:inner}
    \end{equation}
    Lemma~\ref{lem:competing slope} follows from ~\eqref{eq:Yk-Yk-1} and~\eqref{eq:inner}. 
\end{proof}

\medskip
We now have everything to prove Theorem~\ref{thm:main-adapted}.

\begin{proof}[Proof of Theorem~\ref{thm:main-adapted}]

From the extension formula~\eqref{eq:adapted extension}, we see that $T_{\delta}$ is linear and preserves constants. 

Let $X = (X_i)_{i=0}^M$ be an arbitrary adapted extension of $f$. 
For $i = 1, \cdots, M$, let 
\begin{equation*}
    z_i := \frac{X_i - X_{i-1}}{\delta_i}
    \text{\quad and \quad}
    \xi_j^{(i)} := E_j \abs{z_i} = \E[\abs{z_i}\mid \cF_j].
\end{equation*}
Recall the adapted seminorm~\eqref{eq:modular-adapted}. We may rewrite it as
\begin{equation}
    \norm{X}_{\AS(p,\delta)} = \norm{z}_{L^p(\set{1,\cdots, M}\times \d V, \ \J \cdot \delta\otimes\mu)}.
    \label{eq:z norm}
\end{equation}
In the above, $\J \cdot \delta\otimes \mu$ denotes the product measure 
\begin{equation*}
   \set{1,\cdots, M}\times \d V \ni (i,\lambda) \mapsto \J \delta_i \mu(\set{\lambda}).
\end{equation*}

Since $\cF_M = 2^{\d V}$, we have
\begin{equation*}
    \xi_M^{(i)} = E_M\abs{z_i} = \E[\abs{z_i} \mid \cF_M] = \abs{z_i}
    \text{\quad for all $1 \leq i \leq M$.}
\end{equation*}
We also set
\begin{equation*}
    \Xi^{(i)} := \max_{0\leq j \leq M}\xi_j^{(i)}
    \text{\quad for $i = 1,\cdots, M$.}
\end{equation*}

Let $Y = (Y_k)_{k=0}^M:= T_\delta f$. By Lemma~\ref{lem:competing slope}, we have
\begin{equation}
    \frac{\abs{Y_k - Y_{k-1}}}{\delta_k}
    \leq 2(K_\delta \Xi)_k
    \text{\quad for all $1 \leq k \leq M$.}
    \label{eq:Xk-Xk-1}
\end{equation}

 In view of~\eqref{eq:z norm} and~\eqref{eq:Xk-Xk-1}, we have
\begin{equation}
    \norm{T_{\delta} f}_{\AS(p,\delta)}
    \leq 
    2\norm{K_\delta \Xi}_{L^p(\J\cdot \delta\otimes \mu)}.
    \label{eq:final-Adf}
\end{equation}
Since the operator $K_\delta$ from Lemma~\ref{lem:Hardy} only acts on the index variable $i$, Lemma~\ref{lem:Hardy} implies
\begin{equation}
    \norm{K_\delta \Xi}_{L^p(\J \cdot \delta\otimes \mu)}
    \leq (p+p')\norm{\Xi}_{L^p(\J \cdot \delta\otimes \mu)}.
    \label{eq:final-Kd}
\end{equation}

Next, we apply Doob's maximal inequality in Lemma~\ref{lem:doob}.
By the tower property, $(\xi_j^{(i)})_{j=0}^M$ is a
nonnegative martingale. By Lemma~\ref{lem:doob},
\begin{equation*}
    \norm{\Xi^{(i)}}_{L^p(\d V,\mu)}
    \leq p'\norm{z_i}_{L^p(\d V,\mu)}
    \text{\quad for all $1 \leq i \leq M$.}
\end{equation*}
Raising to the $p$-th power and summing over $i$, we have
\begin{equation}
    \J \sum_{i=1}^M \delta_i \E_\mu \Xi_i^p \leq (p')^p \J \sum_{i=1}^M \delta_i \E_\mu \abs{z_i}^p
    \implies
    \norm{\Xi}_{L^p(\J \delta\otimes\mu)} \leq p'\norm{z}_{L^p(\J\delta\otimes\mu)}.
    \label{eq:final-M}
\end{equation}

Since $X$ is arbitrary, the conclusion of the theorem follows from
~\eqref{eq:final-Adf},~\eqref{eq:final-Kd},~\eqref{eq:final-M}, and Lemma~\ref{lem:equivalence}.

\end{proof}

We may now recover the Sobolev extension theorem. 

\begin{proof}[Proof of Theorem~\ref{thm:main-Sobolev-rescaled}]
    Let $\ntree$ be the rescaled tree from Proposition~\ref{prop:rescaling} and let $\hat V$ be the augmented tree from Section~\ref{sect:tree augmentation}. We define $Tf$ to be the restriction of $T_\delta f$ to $V$ with $T_\delta$ from Theorem~\ref{thm:main-adapted}.
    All the desired properties of $T$ follow from ~\eqref{eq:iso adapted sequence and vertex functions}, Lemma~\ref{lem:equivalence}, and Theorem~\ref{thm:main-adapted}.
\end{proof}

\begin{proof}[Proof of Theorem~\ref{thm:main-sobolev}]
    This is a direct consequence of~\eqref{eq:rescaled equivalence} and  Theorem~\ref{thm:main-Sobolev-rescaled}. 
\end{proof}

\section{Complemented subspaces of $\ell_p^n$}
\label{sect:proof-complement}



We first translate the Bernoulli variables in Theorem~\ref{thm:lp complement} into something slightly more concrete.

Let $u_1, \ldots, u_n \in \set{0,1}^m$ such that 
\begin{equation*}
    A_k:= \supp(u_k)
\end{equation*}
forms a complete laminar family, i.e.,
    \LAQcustom{eq:CLalt-1}{CL-1'}{$A_i \cap A_j \in \set{\void, A_i,A_j}$ for all $1 \leq i,j \leq n$;}
    \LAQcustom{eq:CLalt-2}{CL-2'}{for each $\lambda \in \set{1, \cdots, m}$, there exists $i\in \set{1, \cdots, n}$ such that $A_i = \set{\lambda}$.}
    
Equip $\set{1,\cdots, m}$ with the uniform measure.
It is clear that $U_k := \mathbb I_{A_k}$ satisfies the hypotheses of Theorem~\ref{thm:lp complement}, and the action of $\mathcal I_\alpha$ is given by
\begin{equation*}
    \mathcal I_\alpha(x) = \left[
        \sum_{i=1}^n \alpha_i x_i u_i
        \right] \in \R^m \Big/\R \mathbf{1}_m.
\end{equation*}

Every finite rooted tree gives rise to a complete laminar
family via its descendant relation.
The heart of the matter is the following lemma.

\begin{lemma}[Tree representation]\label{lem:hasse}
    Let $\Omega =  \set{1, \cdots, m}$. 
    Let $A_1, \cdots, A_n \subset \set{1, \cdots, m}$ be a complete laminar family in the sense of \eqref{eq:CLalt-1} and \eqref{eq:CLalt-2}. Suppose $A_i \notin \set{\void, \Omega}$ for every $i = 1, \cdots, n$. 
    Then there exists a tree $V$ with 
    \begin{itemize}
        \item leaves $\d V = \set{1, \cdots, m}$,
        \item edges labeled by $\set{1, \cdots, n}$, and
        \item every root-to-leaf path given by
        \begin{equation*}
            \eqindent
            (o,\lambda] = \set{i \in \set{1, \cdots, n}: \lambda \in A_i}.
        \end{equation*}
    \end{itemize}
\end{lemma}

See \cite[Proposition 2.14]{korte2000combinatorial}.

\begin{proof}[Proof of Theorem~\ref{thm:lp complement}]
\newcommand{\Ic}{\mathcal I_\alpha}
\newcommand{\trace}{\mathrm{Tr}\hspace{0sp}|_{\d V}}

Without loss of generality, we may remove Bernoulli variables that are almost surely constants. 
Multiplying by a sign pattern (which is an isometry on $\ell_p^n$) if necessary, we may also assume that
\begin{equation*}
    \text{$\alpha_i > 0$ for all $i = 1, \cdots, n$.}
\end{equation*}
Let $V$ be the (unweighted) tree from Lemma~\ref{lem:hasse}.
We choose weights
\[
a_i = \alpha_i^{-p}
\text{\quad for $i = 1, \cdots, n$}
\]
and define the weighted differentiation map 
\begin{equation}
    \mathcal D_a : \R^V / \R \mathbf 1_V \to \ell_p^n
    \text{\quad , \quad}
    (\mathcal D_a[F])_i = a_i^{1/p}(F(i) - F(\pi(i))).
    \label{eq:Dw}
\end{equation}
Note that $\mathcal D_a$ is a linear isomorphism since $V$ has no cycles. It is also an isometry:
\begin{equation}
    \norm{\mathcal D_a F}_{\ell_p^n}^p = \sum_{i=1}^n a_i \abs{F(i) - F(\pi(i))}^p = \norm{F}_{L^{1,p}(V,a)}^p.
    \label{eq:Dw isometry}
\end{equation}
Thanks to Lemma~\ref{lem:hasse}, the inverse of $\mathcal D_a$ is specified by the root-to-leaf integration 
\begin{equation}
    (\mathcal D_a^{-1}x)(\lambda) - (\mathcal D_a^{-1}x)(o) = \sum_{i : \lambda \in A_i} a_i^{-1/p}x_i = \sum_{i=1}^n \alpha_i x_i u_i(\lambda). 
    \label{eq:Dw inverse}
\end{equation}
Using $\trace$ to denote the induced trace operator
$[F] \mapsto [F|_{\d V}]$ from $\R^V/\R\mathbf{1}_V$
to $\R^{\d V}/\R\mathbf{1}_{\d V}$, we have
\begin{equation}
    \Ic = \trace \circ \mathcal D_a^{-1}
    \text{\quad and \quad}
    \ker \Ic = \mathcal D_a \ker \trace.
    \label{eq:inverse of trace}
\end{equation}
Let $T:\R^{\d V} \to \R^V$ be the extension operator in Theorem~\ref{thm:main-sobolev}. Since $T\mathbf{1}_{\d V} = \mathbf{1}_V$, $T$ factors through
\begin{equation*}
    \overline T : \R^{\d V} / \R \mathbf{1}_{\d V} \to \R^V / \R \mathbf 1_{V}.
\end{equation*}
Define the projection
\begin{equation*}
    P_\alpha := \mathcal D_a \circ \overline T \circ \Ic:\ell_p^n \to \ell_p^n.
\end{equation*}
Thanks to~\eqref{eq:inverse of trace}, we have
\begin{equation*}
    P_\alpha^2 = P_\alpha \text{\quad and \quad} \ker P_\alpha = \ker \Ic.
\end{equation*}
Using~\eqref{eq:Dw isometry} and~\eqref{eq:inverse of trace}, we have
\begin{equation}
    \begin{split}
        \norm{P_\alpha x}_{\ell_p^n} = \norm{\mathcal D_a \overline T \Ic x}_{\ell_p^n} 
        &= \norm{\overline T \Ic x}_{L^{1,p}(V,a)} 
        \\
        \text{(Theorem~\ref{thm:main-sobolev})} \ 
        &\leq C_p\norm{\Ic x}_{L^{1,p}(\d V,a)} \leq C_p \norm{\mathcal D_a^{-1}x}_{L^{1,p}(V,a)} = C_p\norm{x}_{\ell_p^n}.
    \end{split}
    \label{eq:Pc norm}
\end{equation}

This concludes the proof.
\end{proof}



For the reverse implication, we begin with an elementary lemma.

\begin{lemma} \label{lem:extension-projection} 

Let $X$ be a Banach space, let $N\subseteq X$ be a closed subspace, and let 
\[ q:X\longrightarrow X/N \] be the quotient map. The following data are equivalent. 
\begin{enumerate}[(A)] 
\item The map $q$ admits a bounded linear right inverse $S:X/N\longrightarrow X$, i.e., $qS = I_{X/N}$. 

\item There exists a bounded linear map $P:X\to X$ with $P^2 = P$ and $\ker P = N$.
\end{enumerate} 
If either one holds, we have $\norm{P}_{\operatorname{op}} = \norm{S}_{\operatorname{op}}$. 
\end{lemma}

\begin{proof}
    If (A) holds, we define $P = Sq$, so $P^2 = (Sq)(Sq) = S(qS)q = Sq = P$, and $\ker P = \ker q = N$. If (B) holds, we define $S([x]) := Px$. $S$ is well defined, since if $[x] = [y]$, then $x-y \in N = \ker P$ and $Px = Py$. Moreover, $qS([x]) = qP(x) = q(x)$, so $qS = I_{X/N}$. The operator norm estimate follows from the same calculation.
\end{proof}

\begin{proof}[Proof of Theorem~\ref{thm:equivalence between Sobolev and lp complement}]
\newcommand{\Ic}{\mathcal I_\alpha}
The direction Theorem~\ref{thm:main-sobolev}$\implies$Theorem~\ref{thm:lp complement} is given above. We show the reversed implication.

Let $(V,a)$ be an arbitrary weighted rooted tree and let $E \cong V\setminus \set{o}$ be the set of edges $(\pi(v),v)$. For each $v \in E$, define
\begin{equation*}
    u_v := \mathbf 1_{\leaves(v)} \in \set{0,1}^{\d V}
    \text{\quad and \quad}
    \alpha_v := a_v^{-1/p}.
\end{equation*}
Note that $\set{\mathbb{I}_{\supp(u_v)}: v \in E}$ forms a complete laminar family as in the hypothesis of Theorem~\ref{thm:lp complement}.

Let $P_\alpha :\ell_p(E) \to \ell_p(E)$ be the projection map supplied by Theorem~\ref{thm:lp complement}, with $\ker P_\alpha = \ker \Ic$. 

Let $[f] \in \R^{\d V}/ \R\mathbf{1}_{\d V}$. Let $x \in \ell_p(E)$ be such that $\Ic x = [f]$, and we define
\begin{equation*}
    S_\alpha[f] := P_\alpha(x). 
\end{equation*}
By Lemma~\ref{lem:extension-projection}, $S_\alpha$ is well-defined and is a linear right inverse of $\Ic$.

Let $\mathcal D_a$ and $\mathcal D_a^{-1}$ be defined as in~\eqref{eq:Dw} and~\eqref{eq:Dw inverse}. Define the extension map
\begin{equation*}
    \overline T[f] := \mathcal D_a^{-1}S_\alpha[f].
\end{equation*}
We then adjust the constant. Fix an arbitrary reference
$\lambda_0 \in \d V$. Taking any representative $F$ of
$\overline T[f]$, we define
\begin{equation*}
    Tf = F + (f(\lambda_0)-F(\lambda_0))\mathbf{1}_V.
\end{equation*}
This definition is independent of the choice of representative
$F$, and the adjustment does not contribute to the Sobolev seminorm.

Now we estimate the operator norm of $T$. Let $F:V \to \R$ be any extension of $f$, and let $x := \mathcal D_a F$. Then $\Ic x = [f]$. Using~\eqref{eq:Dw isometry} and the operator norm bound from Theorem~\ref{thm:lp complement}, we have
\begin{equation*}
    \norm{Tf}_{L^{1,p}(V,a)} = \norm{\mathcal D_a Tf}_{\ell_p(E)} = \norm{S_\alpha[f]}_{\ell_p(E)} \leq C_p\norm{x}_{\ell_p(E)}  = C_p\norm{F}_{L^{1,p}(V,a)}.
\end{equation*}
The bound follows if we take the infimum over all competing extensions $F$. 

This completes the proof of the reversed implication. 
    
\end{proof}

\bibliographystyle{plain}
\bibliography{SobolevTree}

\appendix
\section{An asymmetric worked example} 
\label{app:example}

In this appendix, we provide an explicit example with $p=3/2$ and $p'=p/(p-1)=3$. The vertices and weights (indexed by the lower vertex) are given below. Let $\phi: \d V \to \R$. 

\begin{center}
\begin{tikzpicture}[x=1.22cm,y=.85cm]
\originalcoordinates
\draw[edge](o)--(a)--(b)--(e);\draw[edge](b)--(f);\draw[edge](a)--(d);\draw[edge](o)--(c);
\node[vertex]at(o){$o$};\node[vertex]at(a){$a$};\node[vertex]at(b){$b$};
\node[vertex]at(c){$c$\\$\phi(c)=0$};\node[vertex]at(d){$d$\\$\phi(d)=4$};
\node[vertex]at(e){$e$\\$\phi(e)=3$};\node[vertex]at(f){$f$\\$\phi(f)=-1$};
\path(o)--(a)node[tag,pos=.5,left]{$a_a=4\sqrt3/5$};
\path(o)--(c)node[tag,pos=.4,right]{$a_c=1/5$};
\path(a)--(b)node[tag,pos=.5,left]{$a_b=\sqrt{3/5}$};
\path(a)--(d)node[tag,pos=.55,right]{$a_d=\frac3{10}\sqrt{3/2}$};
\path(b)--(e)node[tag,pos=.45,left]{$a_e=1/5$};
\path(b)--(f)node[tag,pos=.45,right]{$a_f=4/5$};
\end{tikzpicture}
\end{center}

\subsection{Computing the rescaled tree}
\label{app:rescale}

We compute the rescaled tree $\ntree$ based on Definition~\ref{def:rescaled tree} and Proposition~\ref{prop:rescaling}. 
The Dirichlet minimizer $u_*$ satisfies $u_*(o)=1$ and
$u_*|_{\d V}=0$, and is recursively given by
\begin{equation}
    u_*(v) = \frac{a_v^2}{a_v^2 + C_v^2}u_*(\pi(v))
    \text{\quad for $v\in V\setminus(\set{o}\cup\d V)$},
    \label{eq:u recursive}
\end{equation}
where $C_v$ is recursively given by
\begin{equation}\label{eq:u recursive-2}
C_v=\sum_{w\in\child(v)}D_w
\text{\quad and \quad}
D_v=
\begin{cases}
a_v,&v\in \d V,\\
(a_v^{-2}+C_v^{-2})^{-1/2},&v\notin \set{o}\cup\d V.
\end{cases}
\end{equation}
Starting at the leaves gives
\begin{align*}
D_c&=\frac15,\quad D_d=\frac{3\sqrt6}{20},\quad
D_e=\frac15,\quad D_f=\frac45,\\
C_b&=D_e+D_f=1,\qquad
D_b=\left(\frac53+1\right)^{-1/2}=\frac{\sqrt6}{4},\\
C_a&=D_b+D_d=\frac{\sqrt6}{4}+\frac{3\sqrt6}{20}
=\frac{2\sqrt6}{5},\\
D_a&=\left(\frac{25}{48}+\frac{25}{24}\right)^{-1/2}=\frac45,
\qquad C_o=D_a+D_c=1.
\end{align*}
In particular, we have
\[
u_*(a)=\frac{48/25}{48/25+24/25}=\frac23
\text{\quad and \quad}
u_*(b)=\frac{3/5}{3/5+1}\frac23=\frac14.
\]
Setting $t_v=1-u_*(v)$ and 
$\ell_v=t_v-t_{\pi(v)}$, we have
\[
(\ell_a,\ell_b,\ell_c,\ell_d,\ell_e,\ell_f)
=\left(\frac13,\frac5{12},1,\frac23,\frac14,\frac14\right).
\]
We compute $\J_v =  a_v\ell_v^{p-1}=a_v\sqrt{\ell_v}$ on every edge:
\[
\begin{array}{c|c|c}
v& a_v\sqrt{\ell_v}&\J_v\\\hline
a&(4\sqrt3/5)\sqrt{1/3}&4/5\\
b&\sqrt{3/5}\sqrt{5/12}&1/2\\
c&(1/5)\sqrt1&1/5\\
d&(3\sqrt{3/2}/10)\sqrt{2/3}&3/10\\
e&(1/5)\sqrt{1/4}&1/10\\
f&(4/5)\sqrt{1/4}&2/5
\end{array}
\]
Using $\mu(\lambda) = \frac{\J_\lambda}{\J}$ and $\mu_v = \mu(\leaves(v))$ for $v \notin \d V$, we have
\[
(\mu(c),\mu(d),\mu(e),\mu(f))
=\left(\frac15,\frac3{10},\frac1{10},\frac25\right),\qquad
\mu_a=\frac45,\quad \mu_b=\frac12,\quad \mu_o=1.
\]

We also provide an auxiliary diagram for the conditional probabilities. 

\begin{center}
\begin{tikzpicture}[x=1.22cm,y=.95cm]
\originalcoordinates
\node[vertex](op)at(o){$o$\\$\mu_o=1$};\node[vertex](ap)at(a){$a$\\$\mu_a=4/5$};\node[vertex](bp)at(b){$b$\\$\mu_b=1/2$};
\node[vertex](cp)at(c){$c$\\$\mu_c=1/5$};\node[vertex](dp)at(d){$d$\\$\mu_d=3/10$};
\node[vertex](ep)at(e){$e$\\$\mu_e=1/10$};\node[vertex](fp)at(f){$f$\\$\mu_f=2/5$};
\draw[edge,-{Stealth}](op)--(ap);\draw[edge,-{Stealth}](op)--(cp);
\draw[edge,-{Stealth}](ap)--(bp);\draw[edge,-{Stealth}](ap)--(dp);
\draw[edge,-{Stealth}](bp)--(ep);\draw[edge,-{Stealth}](bp)--(fp);
\path(o)--(a)node[tag,pos=.5,left]{$4/5$};\path(o)--(c)node[tag,pos=.4,right]{$1/5$};
\path(a)--(b)node[tag,pos=.5,left]{$5/8$};\path(a)--(d)node[tag,pos=.55,right]{$3/8$};
\path(b)--(e)node[tag,pos=.45,left]{$1/5$};\path(b)--(f)node[tag,pos=.45,right]{$4/5$};
\end{tikzpicture}
\end{center}


\subsection{Augmenting the tree}
\label{app:augment}

Now we augment the rescaled tree $\ntree$ to $\hat V$ according to Section~\ref{sect:tree augmentation}. 

\begin{tikzpicture}[x=1.15cm,y=1cm,
average/.style={draw,line width=.7pt,rounded corners=2pt,fill=white,align=center,font=\small,inner sep=5pt},
inserted/.style={average,dashed},
path edge/.style={line width=.8pt,-{Stealth[length=2.5mm,width=1.7mm]},shorten <=2pt,shorten >=3pt}]
\foreach \height in {0,-2,-4.5,-6}
\draw[dashed,gray!55] (-4.8,\height)--(3.7,\height);
\node[above,font=\small] at (-5.1,.5) {Waiting period};
\node[above,font=\small] at (4.4,.5) {Common time};
\node[right,font=\small] at (3.8,0) {$s_0=0$};
\node[right,font=\small] at (3.8,-2) {$s_1=1/3$};
\node[right,font=\small] at (3.8,-4.5) {$s_2=3/4$};
\node[right,font=\small] at (3.8,-6) {$s_3=1$};
\draw[<->,>=Stealth,gray!75] (-5.1,0)--(-5.1,-2)
node[midway,left,text=black,font=\small] {$\delta_1=1/3$};
\draw[<->,>=Stealth,gray!75] (-5.1,-2)--(-5.1,-4.5)
node[midway,left,text=black,font=\small] {$\delta_2=5/12$};
\draw[<->,>=Stealth,gray!75] (-5.1,-4.5)--(-5.1,-6)
node[midway,left,text=black,font=\small] {$\delta_3=1/4$};
\node[average] (o) at (0,0) {$o$\\$E_0\phi=11/10$};
\node[average] (a) at (-1.8,-2) {$a$\\$E_1\phi=11/8$};
\node[inserted] (x1) at (2.7,-2) {$x_1$\\$E_1\phi=0$};
\node[average] (b) at (-3,-4.5) {$b$\\$E_2\phi=-1/5$};
\node[inserted] (y) at (0,-4.5) {$y$\\$E_2\phi=4$};
\node[inserted] (x2) at (2.7,-4.5) {$x_2$\\$E_2\phi=0$};
\node[average] (e) at (-4,-6) {$e$\\$E_3\phi=3$};
\node[average] (f) at (-2,-6) {$f$\\$E_3\phi=-1$};
\node[average] (d) at (0,-6) {$d$\\$E_3\phi=4$};
\node[average] (c) at (2.7,-6) {$c$\\$E_3\phi=0$};
\draw[path edge] (o)--(a);
\draw[path edge] (o)--(x1);
\draw[path edge] (a)--(b);
\draw[path edge] (a)--(y);
\draw[path edge] (x1.south)--(x2.north);
\draw[path edge] (b)--(e);
\draw[path edge] (b)--(f);
\draw[path edge] (y.south)--(d.north);
\draw[line width=.8pt,-{Stealth[length=2.5mm,width=1.7mm]},shorten <=2pt,shorten >=3pt]
(x2.south)--(c.north);
\node[font=\small,align=center] at (-.5,-7)
{Solid boxes: original vertices.\qquad Dashed boxes: inserted vertices.};
\end{tikzpicture}

We also have the tail sequence $\Delta_j$, which is the total waiting time remaining before the $j$-th layer. 
\[
(\Delta_1,\Delta_2,\Delta_3)=\left(1,2/3,1/4\right).
\]
Insert $x_1=z_{c,1}, \ x_2=z_{c,2}$ on the path $(o,c]$, at times $1/3, \ 3/4$, respectively, 
and insert $y=z_{d,2}$ on $(a,d]$ at time $3/4$; set
$\widehat V=V \sqcup \set{x_1,x_2,y}$. Since
$\leaves(x_1)=\leaves(x_2)=\{c\}$ and $\leaves(y)=\{d\}$, we have $(\mu_{x_1}, \mu_{x_2}, \mu_{y}) = (1/5,1/5,3/10)$.

\subsection{Adapted extension and restriction to the original tree}
\label{app:extension}

The partitions at the four levels are
\[
\begin{array}{c|l}
k&\mathcal P_k\\\hline
0&\{c,d,e,f\}\\
1&\{c\}\mid\{d,e,f\}\\
2&\{c\}\mid\{d\}\mid\{e,f\}\\
3&\{c\}\mid\{d\}\mid\{e\}\mid\{f\}
\end{array}
\]

At a level-$k$ vertex $v$, $E_k\phi(v) = \E[\phi \mid \cF_k](v)$ is the expected final leaf value conditioned on the path passing through $v$, i.e., 
\begin{equation*}
E_k\phi(v)=\E[\phi(\lambda)\mid\lambda\in \leaves(v)]
= \mu_v^{-1}\sum_{\lambda\in \leaves(v)}\mu_\lambda \phi(\lambda).
\end{equation*}
Using this, we have
\begin{equation*}
    \begin{split}
        E_0\phi
        & =\frac15(0)+\frac3{10}(4)+\frac1{10}(3)+\frac25(-1)=\frac{11}{10}.
        \\
        E_1\phi(a)&=\frac38(4)+\frac18(3)+\frac12(-1)=\frac{11}{8},\\
E_2\phi(b)&=\frac15(3)+\frac45(-1)=-\frac15,
\\
E_3\phi &= \phi.
    \end{split}
\end{equation*}
At $x_1$ and $x_2$, the terminal leaf is $c$, so
$E_1\phi(x_1) = E_2\phi(x_2) = E_3\phi(c) = 0$;
at $y$, the terminal leaf is $d$, so
$E_2\phi(y) = E_3\phi(d) = 4$.

The difference table $D_j\phi=E_j\phi-E_{j-1}\phi$ is then given by the following.
\[
\begin{array}{c|rrrr}
&c&d&e&f\\\hline
D_1\phi&-11/10&11/40&11/40&11/40\\
D_2\phi&0&21/8&-63/40&-63/40\\
D_3\phi&0&0&16/5&-4/5
\end{array}
\]

Let $Y = (Y_k)_{k=0}^3:= T_\delta\phi$ with $T_\delta$ given by formula \eqref{eq:adapted extension}. We have
\begin{equation*}
\begin{split}
        Y_0(o) &= E_0\phi=11/10,
    \\
    Y_1(a)&=\frac{11}{10}+\frac13\frac{11}{40}=\frac{143}{120},
\quad
Y_1(x_1)=\frac{11}{10}-\frac13\frac{11}{10}=\frac{11}{15},
\\
Y_2(b) &=\frac{11}{10}+\frac34\frac{11}{40}-\frac58\frac{63}{40}
=\frac{103}{320},\quad
Y_2(y)=\frac{11}{10}+\frac34\frac{11}{40}+\frac58\frac{21}{8}
=\frac{943}{320},\quad
Y_2(x_2)=\frac{11}{10}-\frac34\frac{11}{10}=\frac{11}{40},
\\
Y_3 &= \phi
\end{split}
\end{equation*}










The final extension in Theorem~\ref{thm:main-sobolev} is the restriction of $Y$ to the original vertices, so 
\begin{equation*}
T\phi(o)=\frac{11}{10},\quad T\phi(a)=\frac{143}{120},\quad
T\phi(b)=\frac{103}{320},\quad T\phi|_{\d V}=\phi.
\end{equation*}

\end{document}